\documentclass[12pt,a4paper]{article}
\usepackage[T1]{fontenc}
\usepackage{lmodern}
\usepackage{amsmath,amssymb,amsthm,mathtools}
\usepackage[a4paper,left=28mm,right=28mm,top=24mm,bottom=26mm]{geometry}
\usepackage{microtype,enumitem,tikz}
\usepackage[hidelinks]{hyperref}
\hypersetup{pdftitle={Contractibility of Pareto and Weak Pareto Solution Sets in Convex Polynomial Optimization},pdfauthor={Tran Nam Trung and Truong Minh Tuyen},pdfsubject={Vector optimization and semialgebraic topology}}
\setlist{itemsep=2pt,parsep=0pt,topsep=4pt}
\allowdisplaybreaks[1]
\newtheorem{theorem}{Theorem}[section]
\newtheorem{proposition}[theorem]{Proposition}
\newtheorem{lemma}[theorem]{Lemma}
\newtheorem{corollary}[theorem]{Corollary}
\theoremstyle{definition}
\newtheorem{example}[theorem]{Example}
\newcommand{\R}{\mathbb R}
\newcommand{\Sol}{\operatorname{Sol}}
\newcommand{\Solw}{\operatorname{Sol}^{\mathrm w}}
\newcommand{\Eff}{\operatorname{Eff}}
\newcommand{\rec}{\operatorname{rec}}
\newcommand{\argmin}{\operatorname*{argmin}}
\title{Contractibility of Pareto and Weak Pareto Solution Sets in Convex Polynomial Optimization}
\author{Tran Nam Trung$^1$ \qquad Truong Minh Tuyen$^2$\\[6pt]
\small $^1$VNU University of Engineering and Technology,  Hanoi, Vietnam\\
\small $^2$Faculty of Mathematics and Informatics,\\
\small Thai Nguyen University of Sciences, Thai Nguyen, Vietnam\\[3pt]
\small $^1$\texttt{tntrung@vnu.edu.vn}\\
\small $^2$\texttt{tuyentm@tnus.edu.vn}}
\date{}
\begin{document}
\maketitle
\begin{abstract}
Let $K$ be a nonempty subset of Euclidean space defined by finitely many convex polynomial inequalities. We prove that for convex polynomial objectives, each nonempty Pareto or weak Pareto solution set is a strong deformation retract of $K$. In particular, both sets are closed and each nonempty one is contractible. The result holds for unbounded $K$ and requires no constraint qualification. For convex quadratic problems on polyhedra, it resolves the Pareto part of Yen's Question~9.8 and both parts of Question~9.10. For weak Pareto solutions, it strengthens Hieu's connectedness theorem to contractibility. We also give two linear objectives on a closed convex semialgebraic set for which the efficient values form a compact arc while each solution set has two connected components.
\end{abstract}

\section{Introduction}\label{sec:intro}

Yen asked whether a convex quadratic vector optimization problem on a polyhedron can have a disconnected solution set, or a solution set that is path-connected but fails to be contractible \cite[Questions~9.8 and~9.10]{Yen2012}. He posed both questions for ordinary and for weak Pareto solutions. They concern the decisions that solve the problem. Passing to their objective values can change the answer, as the example in Section~\ref{sec:examples} will show.

We minimize $F=(f_1,\ldots,f_m)$, with $m\ge1$, on the nonempty set
\begin{equation}\label{eq:feasible}
 K=\{x\in\R^n:g_j(x)\le0,\ 1\le j\le r\}.
\end{equation}
We allow $r=0$, in which case $K=\R^n$. We write $v\le u$ if $v_i\le u_i$ for every $i$, and $v\ll u$ if every inequality is strict. A point $x\in K$ is a \emph{Pareto solution} if no $y\in K$ satisfies $F(y)\le F(x)$ with $F(y)\ne F(x)$. It is a \emph{weak Pareto solution} if no $y\in K$ satisfies $F(y)\ll F(x)$. We denote the two sets by $\Sol(K,F)$ and $\Solw(K,F)$ \cite{Luc1989}.

\begin{theorem}\label{thm:main}
Suppose that all $f_i$ and $g_j$ are convex polynomials on $\R^n$. Each of $\Sol(K,F)$ and $\Solw(K,F)$ is either empty or contractible.
\end{theorem}

\begin{corollary}\label{cor:retract}
Under the hypotheses of Theorem~\ref{thm:main}, both solution sets are closed. Each nonempty one is a strong deformation retract of $K$.
\end{corollary}

Thus, for either nonempty solution set $Z$, there is a continuous deformation of $K$ that fixes every point of $Z$ throughout and ends in $Z$. The possibility of an empty solution set already occurs for the single objective $f(x)=x$ on $\R$.

\begin{corollary}\label{cor:quadratic}
Let $K$ be a nonempty polyhedron and let
$f_i(x)=\tfrac12x^{\mathsf T}Q_ix+q_i^{\mathsf T}x+\alpha_i$,
where each $Q_i$ is symmetric positive semidefinite. Each nonempty Pareto or weak Pareto solution set is a strong deformation retract of $K$.
\end{corollary}
\begin{proof}
A polyhedron is defined by finitely many affine inequalities, so Corollary~\ref{cor:retract} applies.
\end{proof}

Warburton and Benoist established connectedness results for efficient decisions on compact domains \cite{Warburton1983,Benoist1998}. For quadratic objectives, Yen distinguishes this conclusion from Hirschberger's connectedness theorem for the efficient frontier in value space \cite[Corollary~6.2]{Hirschberger2005}, \cite[pp.~324--325]{Yen2012}. Other contractibility theorems use strict quasiconcavity or strict generalized convexity \cite{HuyYen2005,ChenHan2024}. For convex polynomial data, Hieu, K\"obis, K\"obis and Schm\"olling proved weak Pareto connectedness under a boundedness assumption on weighted minimizer sets \cite[Theorem~6.4]{HieuEtAl2025}. Hieu removed that assumption and answered the weak Pareto part of Question~9.8 \cite[Theorem~1 and Remark~18]{Hieu2026}. Theorem~\ref{thm:main} answers the remaining Pareto part of that question and gives the stronger topological conclusion asked about in Question~9.10.

Our proof treats the two solution sets differently on compact domains. We compare ordinary Pareto decisions with their efficient values. For weak Pareto decisions we use the set of pairs consisting of a decision and a weight for which it is optimal. On an unbounded common sublevel set, every objective is affine along a recession direction. The objectives with zero slope determine the weak Pareto set after projection. This reduces the dimension and gives a product decomposition before we pass to the full feasible set.

\section{The compact problem}\label{sec:compact}

Let \(C\subseteq\R^n\) be nonempty, compact, convex and semialgebraic.
Let \(F=(f_1,\ldots,f_m)\), where each \(f_i\) is continuous, convex and
semialgebraic on \(C\). We compare the ordinary Pareto set with its image
under \(F\), and the weak Pareto set with the simplex of scalarization
weights. Both comparisons use the following consequence of Haver's theorem.

\begin{lemma}[Closed maps with convex fibres]\label{lem:closedmap}
Let \(p\colon A\to B\) be a continuous closed surjection between
semialgebraic subsets of Euclidean spaces. If every fibre of \(p\) is
compact and convex, then \(p\) is a homotopy equivalence.
\end{lemma}

\begin{proof}
Semialgebraic sets are locally contractible by compatible triangulation
\cite[Theorem~5.43]{BasuPollackRoy2006}. As finite-dimensional metric
spaces, they are therefore absolute neighbourhood retracts (ANRs)
\cite[Theorem~15.1]{Dugundji1958}. Haver's theorem for closed surjections
between separable metric ANRs applies if, for each fibre \(E\) and each
open neighbourhood \(U\) of \(E\) in \(A\), some neighbourhood of \(E\)
contracts inside \(U\) \cite[p.~460]{Haver1975}.

Fix \(e\in E\) and put \(I=[0,1]\). On \(E\times I\) contract \(E\) to
\(e\) along straight segments. Prescribe the identity on \(U\times\{0\}\)
and the constant \(e\) on \(U\times\{1\}\). Together these prescriptions
define a continuous map to \(U\) on a closed subset of \(U\times I\).
Since \(U\) is an open subset of an ANR, this map extends over an open
neighbourhood of that subset. By compactness of \(I\), the extension
domain contains \(V\times I\) for some open \(V\) with
\(E\subseteq V\subseteq U\). Restriction to \(V\times I\) gives the
contraction required by Haver's theorem.
\end{proof}

\subsection{Ordinary Pareto solutions}

Write \(P=F(C)+\R^m_+\) for the upper image and
\(Y=\Eff(P)\) for its set of minimal elements under the componentwise
order. If \(X=\Sol(C,F)\), then \(Y=F(X)\) and \(X=F^{-1}(Y)\), where
the inverse image is taken in \(C\). These sets are semialgebraic by
the Tarski--Seidenberg theorem \cite[Theorem~2.2.1]{BCR1998}.

\begin{lemma}\label{lem:fibres}
For every \(y\in Y\), the fibre \(F^{-1}(y)\) is compact and convex.
\end{lemma}
\begin{proof}
Minimality of \(y\) gives
\[
 F^{-1}(y)=\{x\in C:f_i(x)\le y_i\text{ for every }i\}.
\]
The right-hand side is a closed convex subset of \(C\).
\end{proof}

\begin{proposition}\label{prop:compact-ordinary}
The ordinary Pareto set \(X=\Sol(C,F)\) is nonempty and contractible.
\end{proposition}
\begin{proof}
A minimizer of \(\sum_i f_i\) belongs to \(X\). Componentwise convexity
of \(F\) implies that \(P\) is convex. It is closed because \(F(C)\) is
compact. Each coordinate is bounded below on \(P\), so every lower
section \(P\cap(a-\R^m_+)\) is compact. Peleg's frontier theorem, applied
with the order reversed, shows that \(Y\) is contractible
\cite[Theorem~4.6]{Peleg1972}.

To see that \(F|_X\colon X\to Y\) is closed, write a relatively closed
subset of \(X\) as \(D\cap X\), with \(D\) closed in \(C\). Then
\[
 F(D\cap X)=F(D)\cap Y
\]
because \(X=F^{-1}(Y)\). The set \(F(D)\) is compact, so the right-hand
side is closed in \(Y\). Lemmas~\ref{lem:fibres} and~\ref{lem:closedmap}
now give \(X\simeq Y\).
\end{proof}

\subsection{Weak Pareto solutions}

Let \(\Delta=\{\lambda\in\R^m_+:\sum_i\lambda_i=1\}\) and put
\(f_\lambda=\sum_i\lambda_i f_i\).

\begin{lemma}\label{lem:scalar}
A point \(x\in C\) is weakly Pareto if and only if it minimizes
\(f_\lambda\) on \(C\) for some \(\lambda\in\Delta\).
\end{lemma}
\begin{proof}
A strict improvement in every coordinate is equivalent to
\(F(x)\in\operatorname{int}P\). Indeed, it is equivalent to
\(F(x)-\varepsilon(1,\ldots,1)\in P\) for some \(\varepsilon>0\).
At a weak Pareto point a supporting hyperplane to \(P\) at \(F(x)\)
thus yields a nonzero vector \(\lambda\) such that
\(\langle\lambda,v-F(x)\rangle\ge0\) for all \(v\in P\).
Since \(P+\R^m_+=P\), all coordinates of \(\lambda\) are nonnegative.
Normalizing their sum to one shows that \(x\) minimizes \(f_\lambda\).
Conversely, a strict improvement in every coordinate strictly decreases
every \(f_\lambda\) with \(\lambda\in\Delta\).
\end{proof}

Boundary weights matter in this characterization. On $[0,1]$ with $F(t)=(t^2,-t)$, every point is Pareto efficient, but $t=0$ minimizes no weighted sum with both weights positive. Indeed the derivative at $0$ is $-\lambda_2$.

\begin{proposition}\label{prop:compact-weak}
The weak Pareto set \(W=\Solw(C,F)\) is nonempty, compact and contractible.
\end{proposition}
\begin{proof}
Consider the compact semialgebraic set
\[
 G=\{(x,\lambda)\in C\times\Delta:
           f_\lambda(x)\le f_\lambda(z)\text{ for all }z\in C\}.
\]
Both coordinate projections are closed. The projection onto \(\Delta\)
is surjective because \(f_\lambda\) attains its minimum on \(C\).
Its fibre over \(\lambda\) is
\((\argmin_C f_\lambda)\times\{\lambda\}\), which is compact and convex.
By Lemma~\ref{lem:scalar}, the image of the other projection is \(W\).
Its fibre over \(x\in W\) consists of the weights in \(\Delta\)
satisfying \(\langle\lambda,F(z)-F(x)\rangle\ge0\) for every \(z\in C\),
with \(x\) fixed. These linear inequalities also define a compact convex
fibre. Consequently \(W\) is nonempty and compact, and
Lemma~\ref{lem:closedmap} gives \(W\simeq G\simeq\Delta\).
\end{proof}

\section{Reduction along a recession direction}\label{sec:recession}

For a nonempty closed convex set $C$, write $\rec(C)$ for the set of
vectors $d$ such that $x+td\in C$ for all $x\in C$ and $t\ge0$.
In finite dimensions, $C$ is unbounded if and only if $\rec(C)$ contains
a nonzero vector \cite[\S8]{Rockafellar1970}.

\begin{lemma}[Affinity along a ray]\label{lem:ray}
Let $p$ be a convex polynomial on $\R^n$. If $p$ is bounded above on
$x_0+\R_+d$, then some $c\le0$ satisfies
\begin{equation}\label{eq:ray}
 p(x+td)=p(x)+ct \qquad (x\in\R^n,\ t\in\R).
\end{equation}
\end{lemma}
\begin{proof}
This is the bounded-ray case of \cite[Lemma~2]{Hieu2026}.
A convex polynomial in one variable of degree at least two has even degree
and positive leading coefficient. Thus $p(x_0+td)=p(x_0)+ct$ for all
$t\in\R$, with $c\le0$. For every $x\in\R^n$, convexity gives
\[
 p(x+td)-ct
 \le \tfrac12p(2x-x_0)+\tfrac12p(x_0+2td)-ct
 =\tfrac12p(2x-x_0)+\tfrac12p(x_0).
\]
The left-hand side is convex in $t$ and bounded above on the whole real
line. It is therefore constant, with value $p(x)$.
\end{proof}

Let $C=\{x\in\R^n:h_j(x)\le0,\ 1\le j\le s\}$ be nonempty and
unbounded, where each $h_j$ is a convex polynomial on $\R^n$.
Choose a unit vector $d\in\rec(C)$ and write $x=z+td$ with
$z\in d^\perp$. By Lemma~\ref{lem:ray}, each constraint has the form
$h_j(z+td)=h_j(z)-\gamma_jt$ with $\gamma_j\ge0$.
The constraints with zero slope define
\begin{equation}\label{eq:projected}
 C'=\{z\in d^\perp:h_j(z)\le0\ \text{whenever }\gamma_j=0\}.
\end{equation}
If at least one $\gamma_j$ is positive, put
$\varphi(z)=\max_{\gamma_j>0}h_j(z)/\gamma_j$. Then $z+td\in C$ if
and only if $z\in C'$ and $t\ge\varphi(z)$. In particular, $C'$ is the
orthogonal projection of $C$. Since $\varphi$ is continuous and
semialgebraic, the map
\begin{equation}\label{eq:epihomeo}
 \Phi\colon C'\times H\longrightarrow C,\qquad
 \Phi(z,u)=z+(\varphi(z)+u)d,\qquad H=[0,\infty),
\end{equation}
is a semialgebraic homeomorphism. If every $\gamma_j=0$, the same
conclusion holds with $H=\R$ and $\Phi(z,u)=z+ud$. This includes $s=0$.

The projected constraints appear in \cite[Theorem~1]{BelousovKlatte2002}.
Hieu gives the height function above and the product description for
two objectives constant along $d$ \cite[Propositions~11 and~13]{Hieu2026}.
The following proposition allows some objectives to decrease along $d$.

\begin{proposition}[One-step reduction]\label{prop:one-step}
With $C,d,C'$ and $H$ as above, let $f_1,\ldots,f_m$ be convex
polynomials on $\R^n$ that are bounded above on $C$. Write
\begin{equation}\label{eq:affine-objective}
 f_i(z+td)=f_i(z)+c_it,\qquad c_i\le0,\qquad J=\{i:c_i=0\}.
\end{equation}
Then the following assertions hold.
\begin{enumerate}[label=\textup{(\roman*)}]
\item If some $c_i<0$, then $\Sol(C,F)=\varnothing$. If every $c_i=0$,
then $\Phi$ induces a semialgebraic homeomorphism
\begin{equation}\label{eq:ordinary-product}
 \Sol(C,F)\cong \Sol(C',F|_{d^\perp})\times H.
\end{equation}
\item If $J=\varnothing$, then $\Solw(C,F)=\varnothing$. If
$J\ne\varnothing$, put $F_J=(f_i)_{i\in J}$. Then $\Phi$ induces a
semialgebraic homeomorphism
\begin{equation}\label{eq:weak-product}
 \Solw(C,F)\cong \Solw(C',F_J|_{d^\perp})\times H.
\end{equation}
\end{enumerate}
Each objective retained on $C'$ is bounded above there.
\end{proposition}
\begin{proof}
Lemma~\ref{lem:ray} supplies \eqref{eq:affine-objective}. If some
$c_i<0$, then each $x\in C$ is dominated by $x+d$ in the ordinary sense.
If all slopes vanish, the objective vector depends only on $z$, and
every $z\in C'$ has a feasible lift. This proves (i).

If all slopes are negative, $x+d$ strictly improves every objective.
Suppose $J\ne\varnothing$, and fix $x=z+td\in C$. We claim that
\begin{equation}\label{eq:weak-iff}
 x\in\Solw(C,F)\quad\Longleftrightarrow\quad
 z\in\Solw(C',F_J|_{d^\perp}).
\end{equation}
A strict improvement in all objectives at $x$ projects to a strict
improvement in the coordinates indexed by $J$. Conversely, suppose
$z'\in C'$ satisfies $f_i(z')<f_i(z)$ for every $i\in J$.
All sufficiently large heights $t'$ above $z'$ are feasible. Moreover,
$f_i(z')+c_it'\to-\infty$ for every $i\notin J$. A single sufficiently
large $t'$ therefore makes $z'+t'd$ a strict improvement in every
objective. This proves \eqref{eq:weak-iff}, and restriction of $\Phi$
gives \eqref{eq:weak-product}. Finally, each retained objective has the
same value at $z\in C'$ and at any feasible lift of $z$.
\end{proof}

\begin{example}\label{ex:zero-slope}
Let $C=\{(z,t):-1\le z\le2,\ t\ge1+z^2\}$ and
$F(z,t)=(z^2,(z-1)^2,-t)$. The vertical direction has slopes
$(0,0,-1)$, so the ordinary Pareto set is empty. On $[-1,2]$, the
weak Pareto set for $(z^2,(z-1)^2)$ is $[0,1]$. Moving to the nearer
endpoint strictly improves both objectives outside this interval, and
the objectives vary in opposite directions on the interval. Hence
\[
 \Solw(C,F)=\{(z,t):0\le z\le1,\ t\ge1+z^2\}
 \cong [0,1]\times[0,\infty).
\]
\end{example}

\begin{corollary}[Reduction to a compact feasible set]\label{cor:core}
Let $C\subseteq\R^n$ be nonempty and defined by finitely many convex polynomial
inequalities, and suppose the convex polynomial objectives are bounded
above on $C$. For either notion of efficiency, each nonempty solution
set $Z$ has a semialgebraic product decomposition
\begin{equation}\label{eq:core}
 Z\cong Z_B\times\R^a\times[0,\infty)^b,\qquad a,b\ge0.
\end{equation}
Here $B$ is a compact feasible set defined by convex polynomial
inequalities in a linear subspace, and $Z_B$ is its solution set for
the same notion of efficiency. The objectives on $B$ are restrictions
of the original objectives, possibly of a subfamily in the weak case.
In particular, $Z$ is contractible.
\end{corollary}
\begin{proof}
If $C$ is bounded, take $B=C$. Otherwise apply
Proposition~\ref{prop:one-step}. The projected problem has the same
form by \eqref{eq:projected}, its solution set is nonempty, and the
retained objectives are bounded above. The ambient dimension decreases
by one at every step, so a compact feasible set is reached after at most
$n$ steps. Each step contributes a factor $\R$ or $[0,\infty)$
to \eqref{eq:core}. This dimension induction also occurs in the scalar
case \cite[Theorem~3]{BelousovKlatte2002}. Propositions~\ref{prop:compact-ordinary} and~\ref{prop:compact-weak}
give contractibility of $Z_B$ and hence of the product.
\end{proof}

\section{The full feasible set}\label{sec:unbounded}

\subsection{Exhaustion by common sublevel sets}

For $a\in\R^m$ put $K(a)=\{x\in K:F(x)\le a\}$. Whenever $x\in K(a)$,
every $z\in K$ satisfying $F(z)\le F(x)$ also belongs to $K(a)$.
Consequently
\begin{align}
 \Sol(K(a),F)&=\Sol(K,F)\cap K(a),\nonumber\\
 \Solw(K(a),F)&=\Solw(K,F)\cap K(a).\label{eq:compat}
\end{align}
Each $K(a)$ is again given by finitely many convex polynomial inequalities.
It may be unbounded, but every objective is bounded above there.

\begin{lemma}\label{lem:exhaust}
Let $Z$ be a nonempty semialgebraic set covered by an increasing
sequence of contractible subspaces $Z_N$. If every compact subset of
$Z$ is contained in some $Z_N$, then $Z$ is contractible.
\end{lemma}
\begin{proof}
Any two points of $Z$ lie in some $Z_N$ and can be joined there by a
path. For $k\ge1$, every continuous map $S^k\to Z$ has compact image,
so it is null-homotopic in some $Z_N$. Thus $Z$ is weakly contractible.
As a semialgebraic set, $Z$ is a separable metric ANR, as in
Section~\ref{sec:compact}, and has the homotopy type of a CW complex
\cite[Theorem~1]{Milnor1959}. Whitehead's theorem
\cite[Theorem~4.5]{Hatcher2002} now gives contractibility.
\end{proof}

\begin{proof}[Proof of Theorem~\ref{thm:main}]
Fix either solution set $Z$ and suppose that $x_*\in Z$. For integers
$N\ge0$, let
\[
 a_N=F(x_*)+N(1,\ldots,1),\qquad Z_N=Z\cap K(a_N).
\]
By \eqref{eq:compat}, $Z_N$ is the solution set of the same kind on
$K(a_N)$. It contains $x_*$, so Corollary~\ref{cor:core} gives its
contractibility. The sets $Z_N$ increase to $Z$ and contain every
compact subset of $Z$ at some finite stage, since each $f_i$ is
continuous. The dominance conditions define $Z$ by a first-order
formula over the reals, hence $Z$ is semialgebraic. The conclusion
follows from Lemma~\ref{lem:exhaust}.
\end{proof}

\subsection{Closedness and the deformation of the feasible set}

The closedness of the ordinary solution set uses the polynomial assumptions on both the objectives and the constraints. We first record their consequence for a chord of a sublevel set.

\begin{lemma}\label{lem:midpoint}
Let $p$ be a convex polynomial on $\R^n$, let $p(a),p(b)\le\beta$, and put $d=(b-a)/2$. If $p(a+d)=\beta$, then
\[
 p(z+td)=p(z)\qquad(z\in\R^n,\ t\in\R).
\]
\end{lemma}
\begin{proof}
The restriction of $p$ to $[a,b]$ is convex, bounded above by $\beta$, and attains $\beta$ at its midpoint. It is constant on that segment. If $a=b$ the assertion is immediate. Otherwise the univariate polynomial $t\mapsto p(a+td)$ is constant on an interval and hence on the whole line. Its slope in Lemma~\ref{lem:ray} is zero.
\end{proof}

\begin{proof}[Proof of Corollary~\ref{cor:retract}]
If $y\in K$ strictly improves every objective at $x$, it does so at all feasible points sufficiently close to $x$. Thus $\Solw(K,F)$ is closed in $K$.

Suppose now that $y$ dominates $x$ in the ordinary sense, and put $d=(y-x)/2$. We show that $z+d$ dominates every feasible $z$ sufficiently close to $x$. For each constraint, either $g_j(x+d)<0$ or Lemma~\ref{lem:midpoint}, with $\beta=0$, gives $g_j(z+d)=g_j(z)$ for all $z$. Hence $z+d$ is feasible for all such $z$. For each objective, convexity gives
\[
 f_i(x+d)\le\tfrac12\bigl(f_i(x)+f_i(y)\bigr)\le f_i(x).
\]
If $f_i(x+d)=f_i(x)$, use Lemma~\ref{lem:midpoint} with $\beta=f_i(x)$ to obtain $f_i(z+d)=f_i(z)$ for all $z$. Every strict inequality at $x$ persists near $x$ by continuity, and at least one is strict since $y$ dominates $x$. Intersecting these finitely many neighbourhoods proves the claim. Thus the complement of $\Sol(K,F)$ is open in $K$. Since $K$ is closed, both solution sets are closed in $\R^n$.

Let $Z$ be either nonempty solution set. It is finite-dimensional and locally contractible by semialgebraic triangulation, and contractible by Theorem~\ref{thm:main}. Dugundji's theorem makes $Z$ an absolute retract for metric spaces \cite[Theorem~15.2]{Dugundji1958}. Since $Z$ is closed in $K$, there is a continuous retraction $r\colon K\to Z$. Convexity of $K$ gives a homotopy in $K$ by
\[
 H(x,t)=(1-t)x+t\,r(x),\qquad 0\le t\le1 .
\]
It starts at the identity, ends at $r$, and fixes each $x\in Z$ throughout.
\end{proof}

The midpoint argument also gives a continuous choice of decisions over the efficient frontier. Set
\[
 D=\{(x,u):x\in K,\ F(x)\le u\},\qquad P=F(K)+\R^m_+.
\]
For any $a,b\in D$, put $v=(b-a)/2$. Each defining polynomial of $D$ is either strictly negative at $a+v$ or invariant under translation by $v$, by Lemma~\ref{lem:midpoint}. Hence $a'+v\in D$ for every $a'\in D$ sufficiently close to $a$. This is the locally nonconical condition of Akemann, Shell and Weaver. Their continuous section theorem applies to the coordinate projection $D\to P$ \cite[Definition~1.1 and Theorem~4.5]{ASW2001}. In each fibre it selects the unique point of least Euclidean norm. Writing this point as $(s(u),u)$ gives a continuous map $s\colon P\to K$ with $F(s(u))\le u$. At every efficient value $u$, equality holds. In the next example, a continuous choice already fails on the efficient frontier.

\section{A compact efficient frontier with disconnected solution sets}\label{sec:examples}

For general convex data, Hieu and coauthors raised the possibility of disconnected solution sets \cite[Remark~6.1]{HieuEtAl2025}. A later construction has a disconnected weak Pareto set on a polyhedral strip with nonlinear convex objectives \cite{TrureTuring2026}. Here both solution sets are disconnected, even with two linear objectives and a compact arc of efficient values.

\begin{example}\label{ex:semidefinite}
In coordinates $(x,y,w)\in\R^3$, consider the linear objectives
$F(x,y,w)=(x,-y)$ on
\begin{equation}\label{eq:SDP}
 K=\left\{(x,y,w): 0\le y\le1,\quad y^4\le x\le2,\quad
      \begin{pmatrix}x&y\\ y&w\end{pmatrix}\succeq0\right\}.
\end{equation}
The feasible set is closed, convex and semialgebraic. Its efficient values
form a compact arc, and each of $\Sol(K,F)$ and $\Solw(K,F)$ has exactly
two connected components.
\end{example}

\begin{figure}[tbp]
\centering
\begin{tikzpicture}[font=\small,>=stealth]
 \begin{scope}[x=4.0cm,y=1.35cm]
  \fill[black!7] (0,2)--(1,2)--(1,1)
     --plot[domain=1:0,samples=60] (\x,{\x^4})--cycle;
  \draw[black!42] (0,2)--(1,2);
  \draw[black!75,thick,dashed] (1,1)--(1,2);
  \draw[->] (-.05,0)--(1.12,0) node[right] {$y$};
  \draw[->] (0,-.07)--(0,2.33) node[above] {$x$};
  \draw[teal!70!black,very thick]
     plot[domain=0:1,samples=60] (\x,{\x^4});
  \fill[teal!70!black] (0,0) circle[radius=1.5pt] (1,1) circle[radius=1.5pt];
  \node[below left] at (0,0) {$0$};
  \draw (1,0)--(1,-.05) node[below] {$1$};
  \draw (0,2)--(-.018,2) node[left] {$2$};
  \node at (.47,1.42) {$D$};
  \node[teal!70!black] at (.57,.51) {$x=y^4$};
 \end{scope}
 \begin{scope}[shift={(6.8cm,0)},x=4.0cm,y=.45cm]
  \fill[teal!11] (.4082483,6)--(1,6)--(1,1)
     --plot[domain=1:.4082483,samples=60] (\x,{1/(\x*\x)})--cycle;
  \draw[->] (-.05,0)--(1.12,0) node[right] {$y$};
  \draw[->] (0,-.2)--(0,6.99) node[above] {$w$};
  \draw[teal!70!black,very thick]
     plot[domain=.4082483:1,samples=60] (\x,{1/(\x*\x)});
  \draw[teal!70!black] (1,1)--(1,6);
  \draw[orange!75!black,very thick,->] (0,0)--(0,6.27);
  \fill[orange!75!black] (0,0) circle[radius=1.5pt];
  \node[below left] at (0,0) {$0$};
  \draw (1,0)--(1,-.15) node[below] {$1$};
  \draw (0,1)--(-.02,1) node[left] {$1$};
  \node[right,orange!75!black] at (.015,3.1) {$X_0$};
  \node[teal!70!black] at (.78,4.3) {$X_+$};
  \node[teal!70!black] at (.63,.57) {$w=y^{-2}$};
  \draw[->,teal!70!black] (.57,5.5)--(.57,6.29);
  \draw[->,teal!70!black] (.90,5.5)--(.90,6.29);
 \end{scope}
\end{tikzpicture}
\caption{Left, the projection $D$ in coordinates $(y,x)=(-f_2,f_1)$.
The solid curve gives the efficient values. The dashed segment completes
the weakly efficient frontier. Right, the ordinary Pareto set in $(y,w)$
coordinates. The least feasible height $y^{-2}$ tends to infinity as
$y\downarrow0$, while the fibre at $y=0$ is the full ray $w\ge0$.}
\label{fig:lifting}
\end{figure}
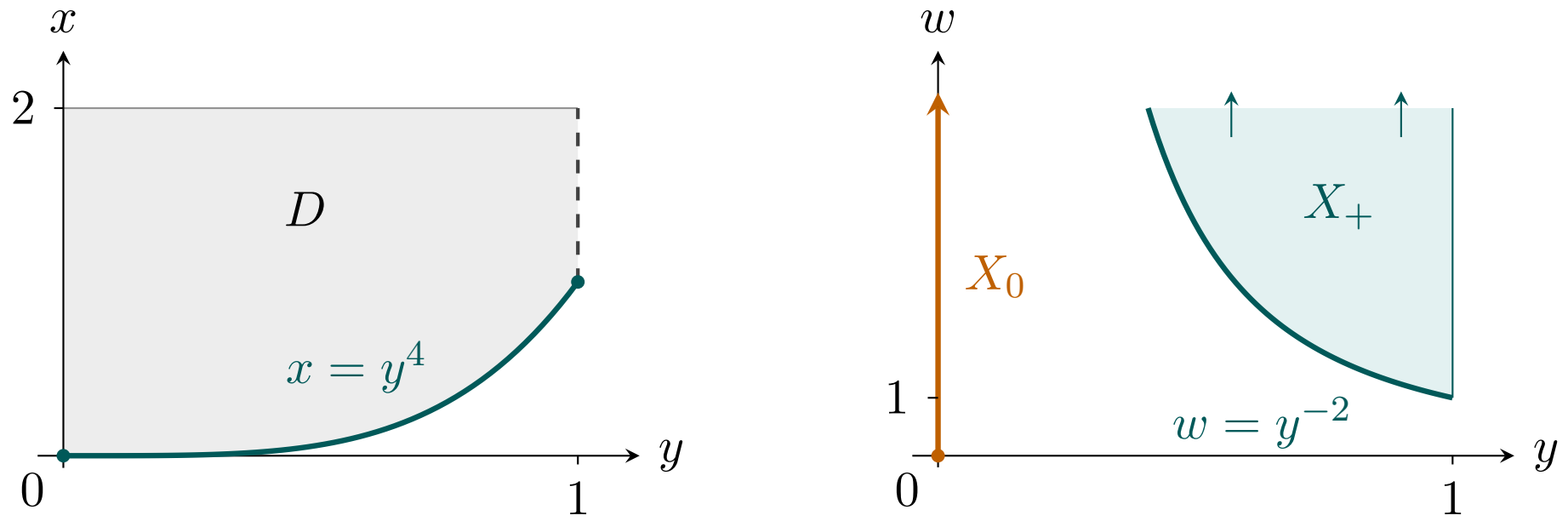

\begin{proof}
The matrix inequality is equivalent to $x,w\ge0$ and $xw\ge y^2$.
The positive semidefinite cone is closed and convex, and $y^4-x$ is convex.
These facts give the stated properties of $K$. Its projection onto the
$(x,y)$-plane is
\[
 D=\{(x,y):0\le y\le1,\quad y^4\le x\le2\}.
\]
For $x>0$ the admissible heights are $w\ge y^2/x$. At $x=0$ one has
$y=0$, and every $w\ge0$ is admissible.

At fixed $y$, replacing $x>y^4$ by $y^4$ strictly improves the first
objective. On the boundary $x=y^4$, increasing $y$ strictly increases
$x$. Thus the efficient values form the compact arc
$Y=\{(y^4,-y):0\le y\le1\}$, and their lifts form the two sets
\[
 X_0=\{(0,0,w):w\ge0\},\qquad
 X_+=\{(y^4,y,w):0<y\le1,\ w\ge y^{-2}\}.
\]
We have $\Sol(K,F)=X_0\sqcup X_+$. The set $X_0$ is a ray,
and the coordinates $(y,w-y^{-2})$ identify $X_+$ with
$(0,1]\times[0,\infty)$. Both sets are relatively closed in their
union. Indeed, $X_0$ is given there by $y=0$, and $w\ge y^{-2}$ prevents
a sequence in $X_+$ with $y\to0$ from converging in $\R^3$. They are
therefore the two connected components. The restriction of $F$ to the
Pareto set fails to be closed, since it sends $X_+$ to
$Y\setminus\{(0,0)\}$.

Every point with $y=1$ is weakly efficient because $-y$ is minimal
there. If $y<1$ and $x>y^4$, choose $y'\in(y,1]$ with $(y')^4<x$.
A feasible lift of $((y')^4,y')$ strictly improves both objectives.
Consequently,
\[
 \Solw(K,F)=X_0\sqcup(X_+\cup T),\qquad
 T=\{(x,1,w):1\le x\le2,\ w\ge1/x\}.
\]
The set $T$ is convex and meets $X_+$ along the ray
$\{(1,1,w):w\ge1\}$. Hence $X_+\cup T$ is path-connected.
The same height estimate near $y=0$ separates it from $X_0$.
Figure~\ref{fig:lifting} shows the two projections.
\end{proof}

Example~\ref{ex:semidefinite} also rules out a representation of $K$
as an affine image of a set defined by finitely many globally convex
polynomial inequalities, even with auxiliary variables. Indeed, suppose
$K=\pi(L)$ for such a set $L$ and an affine map $\pi$. Since every
feasible decision has a lift, dominance depends only on its image, and
\[
 \pi\bigl(\Sol(L,F\circ\pi)\bigr)=\Sol(K,F).
\]
The lifted objectives are affine, so Theorem~\ref{thm:main} makes the nonempty lifted solution set contractible. Its image under $\pi$ is connected. This
contradicts Example~\ref{ex:semidefinite}.

There is an affine semidefinite lift of \eqref{eq:SDP}. Introduce
one variable $s$ and replace $y^4\le x$ by
\[
 \begin{pmatrix}1&y\\y&s\end{pmatrix}\succeq0,\qquad
 \begin{pmatrix}1&s\\s&x\end{pmatrix}\succeq0.
\]
The admissible values of $s$ are $[y^2,\sqrt{x}]$. The objectives
depend only on $(x,y,w)$, so projection preserves both notions of
efficiency. On each lifted solution set the homotopy
$s\mapsto(1-t)s+ty^2$, $0\le t\le1$, retracts the fibres onto the
section $s=y^2$. Thus the example also gives a problem with linear
matrix inequalities whose two solution sets each have two connected
components.

\end{document}